\documentclass[onefignum,onetabnum]{siamonline250211}

\usepackage[siam]{mathnotes_concave_optimization}

\headers{Globally Convergent EIT Reconstruction via Concave Autoencoders}{A. Brojatsch, B. Harrach, and J. Wagner}

\title{A globally convergent EIT reconstruction algorithm based on low-dimensional concave autoencoder parametrization\thanks{A preliminary account appeared in \emph{Oberwolfach Reports}, 21 (2024), pp.~2847--2850.
}}

\author{Andrej Brojatsch\thanks{Goethe University Frankfurt, Frankfurt am Main, Germany
  (\email{brojatsch@math.uni-frankfurt.de}, \email{harrach@math.uni-frankfurt.de}, \email{jwagner@math.uni-frankfurt.de}).}
\and Bastian Harrach\footnotemark[2]
\and Johannes Wagner\footnotemark[2]}

\ifpdf
\hypersetup{
  pdftitle={A globally convergent EIT reconstruction algorithm based on low-dimensional concave autoencoder parametrization},
  pdfauthor={A. Brojatsch, B. Harrach, and J. Wagner}
}
\fi

\begin{document}

\maketitle

\begin{abstract}
	We develop a globally convergent algorithm for a reduced reconstruction problem in electrical impedance tomography (EIT).
	We reformulate the finite-dimensional \calderon problem as a general concave programming problem (concave minimization on a convex set) which can be solved by polyhedral outer approximation (OA).
	This is a standard technique from global optimization, provably convergent but computationally expensive.
	To make it tractable, we combine it with a dimension reduction step based on a concave neural network.
	Upper and lower bounds on the reduced objective certify the optimization error. 
	On synthetic low-resolution lung phantoms with exact data, the method yields good  reconstructions.
	For noisy data, relaxing the semidefinite constraint by a shift calibrated to the noise model improved reconstruction quality in our tests.
\end{abstract}



\section{Introduction}

\begin{figure}[tbhp]
	
	\begin{center}
				\input{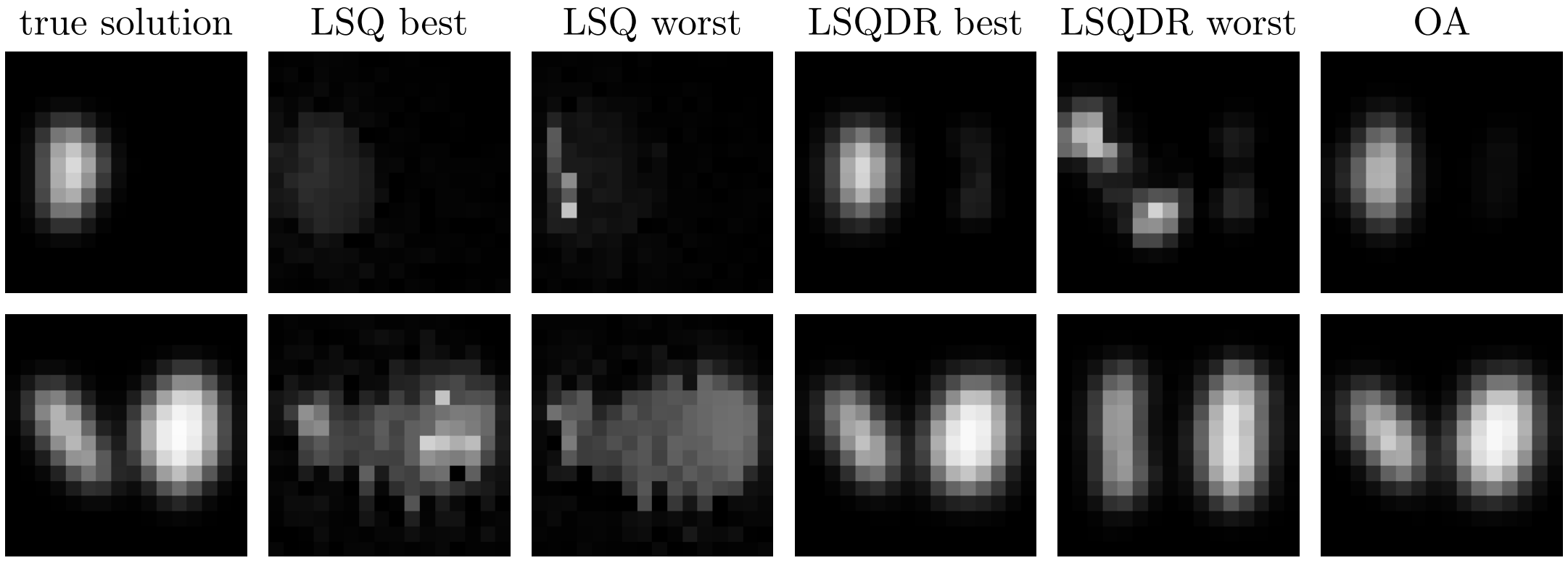}
	\end{center}
	\caption{Comparison of reconstruction methods for test images $x_{221}$ and $x_{540}$ from \cref{fig:bestworst} and \cref{fig:oaoverviewslack} with $1\%$ relative noise.
	The local least-squares reconstruction quality depends on the starting point.}
	\label{fig:headlinefig}
\end{figure}

Electrical impedance tomography (EIT) aims to reconstruct the spatially dependent conductivity distribution within a domain (e.g., a patient’s body) from current–voltage measurements taken on parts of the boundary. 
Mathematically, this amounts to recovering this conductivity from the Neumann-to-Dirichlet operator.
In the finite-dimensional setting, conductivities are restricted to a finite resolution by dividing the body into a fixed pixel partition and attaching $\ntddimension + 1$ electrodes to the boundary, one of which is grounded.
Assuming the unknown conductivity is constant inside each pixel and its values lie within the bounds $0<a<b$, it can be identified with the vector $x \in [a,b]^\numpixels$.
Approximating the solution of the governing PDEs using finite elements, the Neumann-to-Dirichlet operator then takes the form
\begin{equation*}
	\ntd: [a,b]^\numpixels 
	\to 
	\symmpd^\numelectrodes, \qquad 
	x 
	\mapsto
	P\left( \sum_{i=1}^{\numpixels} x_i B_i\right)^{-1} P^T.
\end{equation*}
Here and in the following, $\symm^{\ntddimension} \subset \R^{\ntddimension \times \ntddimension}$ denotes the space of real-valued symmetric $\ntddimension \times \ntddimension$ matrices, while $\symmpd^\ntddimension \subset \symmpsd^\ntddimension \subset \symm^{\ntddimension} $ denote the cones of positive definite and positive semidefinite matrices, respectively. 
With these definitions, the matrices $B_i \in \symmpsd^{\femdimension}$, $i = 1, \dots, \numpixels$ are the so-called elementary \say{pixel-stiffness} matrices, with $\femdimension$ being the dimension of the finite element grid \cite{harrachIntroductionFiniteElement2021, harrachFullyGlobalizedSolver2026}. 
The matrix $P$ is a projection matrix of rank $\numelectrodes$, selecting the boundary elements.
It projects the finite element solution to the boundary elements associated with the electrodes.
Reconstructing the conductivity $\truesolution$ from the measurements $\Yhat = \ntd(\truesolution)$, \ie
\begin{equation}\label{eq:finitecalderon}
	\text{reconstruct}\quad  \truesolution\in[a,b]^\numpixels \subset\R^\numpixels_{>0} \quad \text{from} \quad \Yhat \in \symmpd^\ntddimension \tag{C}
\end{equation}
is called the (finite-dimensional) \calderon problem.
It is nonlinear and severely ill-posed, but whenever the number of measurements is sufficiently large, it is uniquely solvable \cite{harrachCalderonProblemFinitely2023}.
In practice, we only have access to noisy measurements $\Ydelta \in \symmpd^{\ntddimension}$.
A typical solution algorithm for \cref{eq:finitecalderon} tries to minimize a regularized data-fitting function like
\begin{equation*}
	\| \ntd(x) - \Ydelta \|^2_F  + \operatorname{Regularization} \rightarrow \min !
\end{equation*}
Local solvers for this objective can be fast, but their performance depends on the problem and the starting point. 
In general it is unclear whether these methods converge globally, with notable exceptions being 
the case of two unknown radial conductivities and exact data, where it has been proven that no spurious critical points exist \cite{albertiNonconvexityIssueRadial2026} and the related discrete inverse Robin transmission problem \cite{harrachUniquenessStabilityGlobal2021}.
In this work we present a proof-of-concept globally convergent EIT reconstruction method, which uses a reformulation of \cref{eq:finitecalderon} as a semidefinite optimization problem.
Related semidefinite reformulations were developed for \cref{eq:finitecalderon} in \cite{harrachCalderonProblemFinitely2023} and for an inverse Robin transmission problem in \cite{harrachSolvingInverseElliptic2022}.
It has been shown that the Neumann-to-Dirichlet operator is convex \wrt the semidefinite, or Loewner, order of operators \cite{harrachIntroductionFiniteElement2021, harrachCalderonProblemFinitely2023}:
For $A,B \in \symm^\ntddimension$, we write $A \semdefleq B$ whenever $B-A$ is positive semidefinite.
This defines a partial order on $\symm^\ntddimension$. 
We call a function $\ntd: C \to \symm^\ntddimension$, defined on a convex set $C$, convex if for $x,y \in C$ and $t \in [0,1]$ it holds that
\begin{equation*}
	\ntd\left( t x + (1-t)y\right)
	\semdefleq
	t \ntd\left(x\right) + (1-t)\ntd\left(y\right).
\end{equation*}
Throughout this work, we denote the element-wise order for vectors $x,y \in \R^\numpixels$ with $x \leq y$.
With this notation, the Neumann-to-Dirichlet operator \ntd is monotonically non-increasing, \ie $x \leq y$ implies $\ntd(y) \semdefleq \ntd(x)$, and homogeneous of degree $-1$.
To utilize this convexity and monotonicity of \ntd, we reformulate \cref{eq:finitecalderon} as 
\begin{equation*}
	\trace {\Yhat - \ntd(x)} = 0
	\quad \st \quad
	\ntd(x)
	\semdefleq
	\Yhat.
\end{equation*}
Indeed, the inequality $\ntd(x) \semdefleq \Yhat$ implies that the eigenvalues $\lambda_i\left(\Yhat - \ntd(x)\right)$, $i = 1,\dots, \ntddimension$ are non-negative, so
\begin{equation*}
	\trace{\Yhat - \ntd(x)}
	=
	\sum_{i=1}^{\ntddimension} \lambda_i\left(\Yhat - \ntd(x)\right)
	\geq
	0.
\end{equation*}
Whenever this trace vanishes, so must all the eigenvalues and hence $\Yhat = \ntd(x)$.
This observation yields the following equivalent formulation of \cref{eq:finitecalderon}
\begin{equation}\label{eq:concavecalderon}
	\frac{1}{\ntddimension}\trace{\hat{Y} - \ntd(x)} \to \min !\quad \st \quad x \in [a,b]^\numpixels, \quad \ntd(x) \semdefleq\hat{Y}. \tag{CC}
\end{equation}
Since $\ntd$ is convex, the objective is a concave function.
The problem \cref{eq:concavecalderon} thus amounts to minimizing a concave function over a compact and convex set. 
Problems of this type are sometimes called General Concave Programming (GCP) problems \cite{tuyConvexAnalysisGlobal2016}.
They have been extensively studied and a class of globally convergent algorithms exists \cite{bensonBranchBoundouterApproximation1991, hoffmanMethodGloballyMinimizing1981, horstConcaveMinimizationConical1991, tuyConvexAnalysisGlobal2016}. 
These algorithms are computationally very expensive and quickly become intractable.
Possible remedies are data-driven models, which can be used to incorporate prior knowledge into the solution of inverse problems \cite{arridgeSolvingInverseProblems2019} or
combined with (convex) optimization techniques to obtain convergence guarantees \cite{mukherjeeLearnedReconstructionMethods2023}.
Previous work suggests that medical lung images can be represented effectively in a latent space of dimension $16$ using a Variational Autoencoder (VAE) \cite{seoLearningBasedMethodSolving2019}.
To make global convergence feasible, we combine OA with a VAE-based dimension reduction, using a suitably constrained network architecture which preserves the concavity of the objective.
This approach was first outlined in \cite{harrachAutoencoderbasedGlobalConcave2024}.
Here we give the full concave variational autoencoder (CVAE) construction, analyze the approximate solutions obtained by OA and study how dimension reduction and measurement noise affect the resulting images (see \cref{fig:headlinefig}).\\

The paper is organized as follows.
In \cref{sec:globalgcp}, we describe the outer approximation algorithm for GCP and prove its global convergence.
In \cref{sec:cvae}, we derive a concave variational autoencoder architecture and show that the reduced reconstruction problem is again a GCP problem.
In \cref{sec:experiments}, we compare the method to local least-squares solvers on a synthetic test data set.
We discuss the results and limitations in \cref{sec:discussion}.

\section{Global convergence for GCP}\label{sec:globalgcp}
In the following, we consider the general problem
\begin{equation}\label{eq:OAproblem}
	f(x) \rightarrow \min ! \quad  \st \quad  
	g(x) 
	\leq 
	0\tag{\ensuremath{GCP}},\quad x \in \polk{0}
\end{equation}
with a concave function $f:D\to\R$ defined on a convex subset $D \subset \R^\numpixels$, a convex function $g:D\to\R$ and a compact convex polytope $\polk{0} \subset \operatorname{int} D$. 
We assume the existence of at least one feasible point, in which case the feasible set $\feasibleset = \{x \in D:~ g(x) \leq 0\} \cap \polk{0}$ is nonempty, compact and convex. 
Note that \cref{eq:concavecalderon} fits into this framework for $\Ydelta = \Yhat$ with the choices $D = \R^\numpixels_{>0}$ and
\begin{equation}\label{eq:GCPfg}
	f(x):= \frac{1}{\ntddimension}\trace{\Ydelta - \ntd(x)}, \quad 
	g(x) := \lambda_{\max}(\ntd(x) - \Ydelta), \quad 
	\polk{0} = [a,b]^\numpixels.
\end{equation}
One of the simplest globally convergent algorithms for GCP is the so-called Outer Approximation method (OA). 
It is a very general relaxation technique with a wide range of applications in global optimization (see \eg Chapter 2 in \cite{horstGlobalOptimization1996}).
In the GCP setting, the procedure exploits two simple properties: The minimum of a concave function over a compact convex set is attained at an extreme point and in the special case of a convex polytope, the set of extreme points, or vertices, is finite and can be algorithmically enumerated.
More specifically, instead of searching for extreme points of \feasibleset, we consider the relaxation
\begin{equation}\label{eq:OAsubproblem}
	f(x) \rightarrow \min ! \quad  \st \quad  x \in \polka, 
\end{equation}
where $\polka \subset \polk{0} \subset D$ is a convex polytope containing the feasible region \feasibleset.
The concavity of $f$ then implies the existence of a vertex $\optvk{k}$ with $ f(\optvk{k}) = \min_{x \in \polk{k}} f(x)$, 
which solves \cref{eq:OAsubproblem}.
Whenever \optvk{k} is feasible for \cref{eq:OAproblem}, it follows from $\feasibleset \subset \polka$ that
\begin{equation}\label{eq:feasiblevertexsolves}
	\min_{x \in \feasibleset} f(x)
	\leq
	f(\optvk{k}) 
	= 
	\min_{x \in \polk{k}} f(x)
	\leq
	\min_{x \in \feasibleset} f(x),	
\end{equation} 
so \optvk{k} is a solution of \cref{eq:OAproblem}.
If this is not the case, it follows from convexity of $\feasibleset$ that \optvk{k} can be separated from \feasibleset using a separating hyperplane or \say{cut}, given by an affine function $l_k: \R^\numpixels \to \R$ that satisfies
\begin{equation}\label{eq:validcut}
	l_k(\optvk{k}) > 0, \quad \text{and} \quad l_k(x) \leq 0, \text{ for all } x \in \feasibleset.
\end{equation}
Such a cut $l_k(x)$ is called valid.
Iterating this process, we obtain the following procedure for finding solutions of \cref{eq:OAproblem}:

\begin{algorithm}[H]
	\caption{Basic Outer Approximation}\label{algo:OAbasic}
	\KwIn{Concave function $f$, convex function $g$, polytope $\polk{0} \supset \feasibleset$.}
	\KwOut{Vertex $\optvk{k}$ solving \cref{eq:OAproblem}.}
	$k = 0$\\
	\While{true}{
		Compute a vertex $\optvk{k} \in \argmin{x \in \polk{k}} f(x)$\\
		\If{$\optvk{k} \in \feasibleset$}{
			\Return $\optvk{k}$}		
		Choose a cut $l_k$ satisfying \cref{eq:validcut}\\
		$\polk{k+1} := \polk{k} \cap \{x:~ l_k(x) \leq 0\}$\\
		$k = k + 1$
	}
\end{algorithm}
\vspace{.25cm}

\begin{figure}[tbhp]
	\centering
	\input{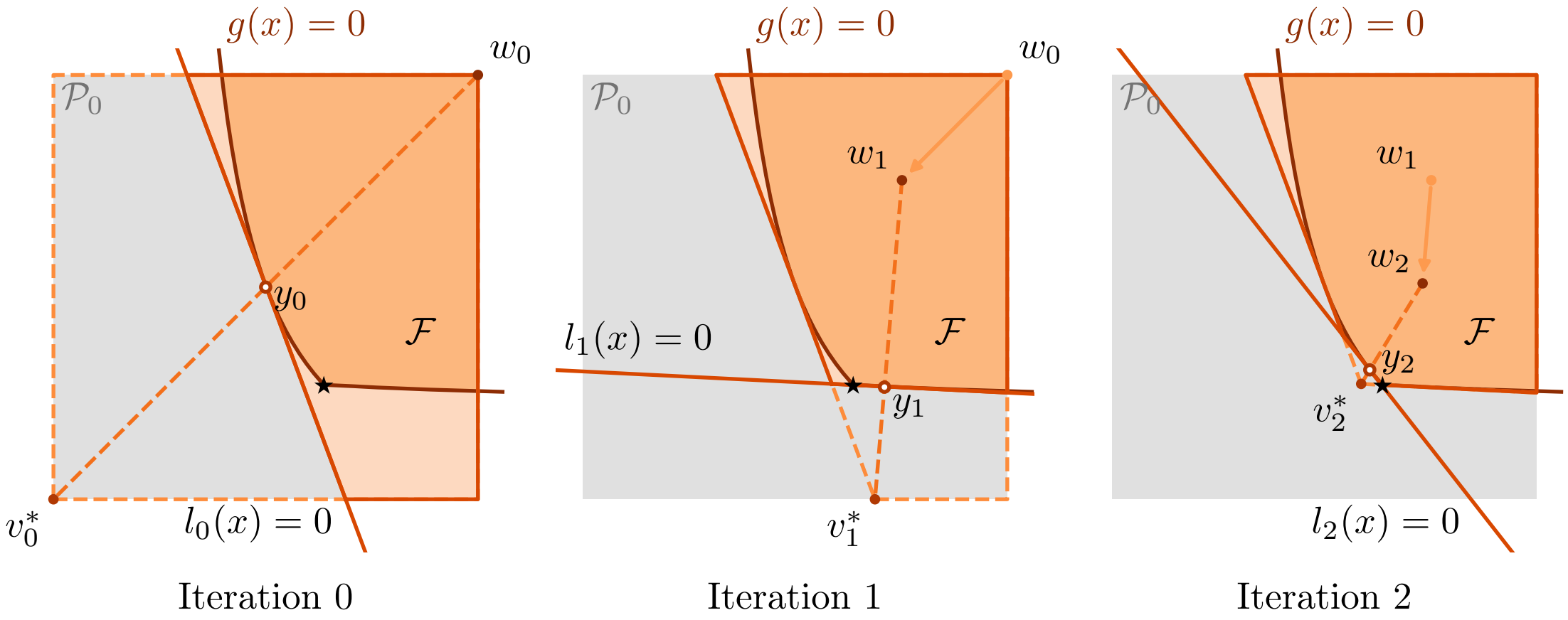}
	\caption{
		Schematic of the cuts described in \cref{eq:pprojection}, \cref{eq:validcuts} and \cref{eq:innerpointupdate}, applied to \cref{eq:OAproblem}, global minimum marked by $\star$.
		In each iteration the minimal vertex $\optvk{k}$ is projected to the boundary point $\boundvk{k}$ along the ray from the inner point $\innerpointk{k}$ (filled circle) and then removed by linearizing $g$ and adding the corresponding linear constraint $l_k(x) \leq 0$ to $\polk{k}$. 
		After an improvement of the best feasible point, the inner point moves from $\innerpointk{k-1}$ (light circle) to $\innerpointk{k}$.}
	\label{fig:visualizecut}
\end{figure}

Of course convergence of \cref{algo:OAbasic} depends on the choice of cuts.
Linearizing the constraint at the minimal vertex $\optvk{k}$ yields the so-called Kelley cutting plane algorithm \cite{kelleyCUTTINGPLANEMETHODSOLVING}.
In practice, Kelley-cuts can be improved, by first projecting $\optvk{k}$ to the point $\boundvk{k}$ on the boundary of $\feasibleset$ and linearizing the constraint at $\boundvk{k}$ \cite{hoffmanMethodGloballyMinimizing1981}.
If we have access to a strictly feasible point $\innerpoint$, we can compute
\begin{equation}\label{eq:pprojection}
	\begin{aligned}
		&t^\ast 
		:= 
		\argmax{t \in [0,1]} ~t \quad 
		\st \quad 
		\innerpoint + t \left( \optv_{k} - \innerpoint \right) \in \feasibleset, \\
		&\boundvk{k} 
		:= 
		\innerpoint + t^\ast \left( \optv_{k} - \innerpoint \right).
	\end{aligned}
\end{equation}
Linearizing $g$ with a subgradient $\subgradient \in \partial g(\boundvk{k})$ then gives the cut
\begin{equation} \label{eq:validcuts}
	l_k(x) 
	:= 
	\subgradient^T(x - \boundvk{k}) + g(\boundvk{k}).
\end{equation}
Typically the projection step \cref{eq:pprojection} is not exact, but solved with a bracketed solver returning two numbers $0 \leq t_k^- < t_k^+ < 1$ with
\begin{equation}\label{eq:projbracket}
	\boundvk{k}^\pm := w_k + t_k^\pm\left(\optvk{k} - w_k\right), 
	\quad 
	g(\boundvk{k}^-) \leq 0 \leq g(\boundvk{k}^+).
\end{equation}
To prove convergence, we will assume that projections satisfy
\begin{equation}\label{eq:pproj_reltol}
	\|\boundvk{k}^+ - \boundvk{k}^-\|_2 \leq \rho\|\optvk{k} - \boundvk{k}^-\|_2,
\end{equation}
so they are computed with a fixed relative tolerance $\rho \in (0,1)$.
The cuts can then be defined using the upper bracket endpoint $\boundvk{k}^+$, so no part of the feasible set is removed.
This added projection also allows us to bound the optimal value: The feasible points $\boundvk{k}^-$ provide an upper bound on the optimal value, since
\begin{equation}\label{eq:OAub}
	\min_{x \in \feasibleset} f(x)
	\leq
	\min_{j=0,\dots,k} f(\boundvk{j}^-)
	=: \OAubk{k}.	
\end{equation}    
We denote by $\bestxfeasiblek{k}$ the feasible point where $\OAubk{k}$ is attained.
Since $\feasibleset \subset \polk{k}$, we also get
\begin{equation}\label{eq:OAlb}
	\min_{x \in \feasibleset} f(x)
	\geq
	\min_{x \in \polk{k}} f(x)
	=
	f(\optvk{k}) 
	=: 
	\OAlbk{k},
\end{equation}
so that $\OAlbk{k}$ provides a lower bound on the optimal value.
These cuts \cref{eq:validcuts} are valid independently of the inner point $\innerpoint$.
We use this freedom to move the inner point towards promising regions of the feasible set:
When the current candidate $\boundvk{k}^-$ improves the upper bound, we move $\innerpoint$ towards it by solving
\begin{equation}\label{eq:innerpointupdate}
	\begin{aligned}
		w_{k+1} &:= w_k + h_k(\bestxfeasiblek{k} - w_k), \\
		h_k &:= \max\{h \in [0, \omega]: \: g(w_k + h(\bestxfeasiblek{k} - w_k)) \leq -\eta\},
		\quad 0<\omega\leq 1.
	\end{aligned}
\end{equation}
Here $h_k$ is the largest step in $[0, \omega]$ that keeps the margin $\eta$ to the boundary, which preserves the strict feasibility of $w_{k+1}$.
The value $\omega>0$ bounds how far $\innerpoint$ is updated towards $\bestxfeasiblek{k}$.
\cref{fig:visualizecut} illustrates this update.
While \cref{algo:OAbasic} only converges in an asymptotical sense, \ie it is infinite in general, we can use the bounds from \cref{eq:OAub} and \cref{eq:OAlb} to prove convergence to approximate solutions. 
Following \cite{tuyConvexAnalysisGlobal2016}, we call a point $\optx \in \feasibleset$ a global $\optthreshold$-optimal solution of \cref{eq:OAproblem}, if $f(\optx) \leq \min_{x \in \feasibleset} f(x) + \optthreshold$.
For a fixed optimality threshold $\optthreshold>0$, $\bestxfeasiblek{k}$ is a global $\optthreshold$-optimal solution whenever $\OAubk{k}-\OAlbk{k}\leq \optthreshold$.
For an exact boundary projection and fixed inner point, convergence and finite termination are given in \cite{hoffmanMethodGloballyMinimizing1981}.
We follow \cite{tuyConvexAnalysisGlobal2016} to give a proof that allows for inexact boundary projections and moving inner points. 

\begin{theorem}\label{thm:oaconvergence}
	Let $\eta > 0$, $\rho \in (0,1)$ and let $(\innerpointk{k})_{k \in \N} \subset \polk{0}$ be a sequence of inner points with $g(\innerpointk{k}) \leq -\eta$ for all $k$.
	Let $(\optvk{k})_{k \in \N}$ be the sequence of minimal vertices generated by \cref{algo:OAbasic} with the cuts
	\begin{equation*}
		l_k(x) := s_k^T(x - \boundvk{k}^+) + g(\boundvk{k}^+),
		\qquad
		s_k \in \partial g(\boundvk{k}^+),
	\end{equation*}
	where $\boundvk{k}^\pm$ satisfy \cref{eq:projbracket} and \cref{eq:pproj_reltol}, and suppose the procedure does not terminate, \ie $\optvk{k} \notin \feasibleset$ for all $k$.
	Let $\OAubk{k} = f(\bestxfeasiblek{k})$ and $\OAlbk{k}$ be the bounds \cref{eq:OAub} and \cref{eq:OAlb}.
	Then the following holds.
	\begin{enumerate}[(i)]
		\item The cuts are valid, \ie $l_k(\optvk{k}) > 0$ and $l_k(x) \leq 0$ for all $x \in \feasibleset$.
		\item We have $\|\optvk{k} - \boundvk{k}^-\|_2 \to 0$, and every accumulation point $\optvacc$ of $(\optvk{k})_{k \in \N}$ solves \cref{eq:OAproblem}.
		\item We have $\OAubk{k} - \OAlbk{k} \to 0$ and $f(\bestxfeasiblek{k}) \to \min_{x \in \feasibleset} f(x)$.
		\item For every $\optthreshold > 0$, the stopping criterion $\OAubk{k} - \OAlbk{k} \leq \optthreshold$ is met after finitely many iterations.
		In this case $\bestxfeasiblek{k}$ is a $\optthreshold$-optimal solution of \cref{eq:OAproblem}.
	\end{enumerate}
\end{theorem}
\begin{proof}
	Note that (i) and (ii) follow from Lemma 6.4, Theorem 6.5 and Corollary 6.3 in \cite{tuyConvexAnalysisGlobal2016}, but we give a proof here for completeness.
	For (i), consider the subgradient inequality for $x \in \feasibleset$, \ie
	\begin{equation}\label{eq:subgradineq}
		l_k(x)
		=
		s_k^T(x - \boundvk{k}^+) + g(\boundvk{k}^+)
		\leq
		g(x) \quad \text{for all } x \in D.
	\end{equation}
	This gives $l_k(x) \leq g(x) \leq 0$, so the cut does not remove any part of the feasible set.
	For the separation, we write $\boundvk{k}^+ = (1 - t_k^+) \innerpointk{k} + t_k^+ \optvk{k}$ with $t_k^+ \in (0,1)$.
	Since $l_k$ is affine and $l_k(\innerpointk{k}) \leq g(\innerpointk{k}) \leq -\eta$ by \cref{eq:subgradineq}, we get
	\begin{equation}\label{eq:cutatvertex}
		0
		\leq
		l_k(\boundvk{k}^+)
		=
		t_k^+\, l_k(\optvk{k}) + (1 - t_k^+)\, l_k(\innerpointk{k})
		\leq
		t_k^+\, l_k(\optvk{k}) - (1 - t_k^+)\,\eta.
	\end{equation}
	This yields $l_k(\optvk{k}) \geq \frac{1 - t_k^+}{t_k^+}\eta > 0$.
	Next, we show $l_k(\optvk{k}) \to 0$.
	Since $g$ is convex and finite on $D$ and $\polk{0} \subset \operatorname{int} D$ is compact, the subgradients of $g$ are uniformly bounded on $\polk{0}$ \cite[Thm.~2.6]{tuyConvexAnalysisGlobal2016}, \ie there exists $C_g > 0$, such that $\|s\|_2 \leq C_g$ for all $s \in \partial g(x)$, $x \in \polk{0}$.
	Note that all points $\optvk{k}$, $\innerpointk{k}$ and $\boundvk{k}^\pm$ lie in the convex set $\polk{0}$.
	For $j > k$ we have $\optvk{j} \in \polk{j} \subset \polk{k+1}$, hence $l_k(\optvk{j}) \leq 0$ and we get
	\begin{equation}\label{eq:separation}
		0
		<
		l_k(\optvk{k})
		=
		l_k(\optvk{j}) + s_k^T(\optvk{k} - \optvk{j})
		\leq
		C_g \|\optvk{k} - \optvk{j}\|_2.
	\end{equation}
	Suppose now $l_{k_q}(\optvk{k_q}) \geq \varepsilon > 0$ for an infinite sequence $(k_q)_{q\in \N}$.
	Since $(\optvk{k_q})_{q\in \N} \subset \polk{0}$ is bounded, we can assume it converges after passing to a subsequence.
	We then get
	\begin{equation*}
		0
		<
		\varepsilon
		\leq
		C_g\|\optvk{k_q} - \optvk{k_{q+1}}\|_2 \to 0,
	\end{equation*}
	which is a contradiction, so $l_{k}(\optvk{k}) \geq \varepsilon$ only for finitely many $k \in \N$.
	Because $l_{k}(\optvk{k}) > 0$ for all $k \in \N$, the sequence must converge to $0$.
	To prove (ii), note that since $f$ is concave, $g$ is convex and both are finite on $D$, they are continuous on the compact set $\polk{0} \subset \operatorname{int} D$ \cite[Prop.~2.3]{tuyConvexAnalysisGlobal2016}.
	First, we show that $\boundvk{k}^+$ approaches $\optvk{k}$.
	Rearranging \cref{eq:cutatvertex} and using $l_k(\boundvk{k}^+) = g(\boundvk{k}^+) \geq 0$ and $t_k^+ \leq 1$ gives
	\begin{equation*}
		1 - t_k^+ \leq \frac{l_k(\optvk{k})}{\eta}.
	\end{equation*}
	From $\boundvk{k}^+ = (1 - t_k^+) \innerpointk{k} + t_k^+ \optvk{k}$ we get $\optvk{k} - \boundvk{k}^+ = (1 - t_k^+)(\optvk{k} - \innerpointk{k})$ and so
	\begin{equation*}
		\|\optvk{k} - \boundvk{k}^+\|_2
		=
		(1 - t_k^+)\,\|\optvk{k} - \innerpointk{k}\|_2
		\leq
		\frac{\operatorname{diam}(\polk{0})}{\eta}\, l_k(\optvk{k}).
	\end{equation*}
	Since $l_k(\optvk{k}) \to 0$, $\|\optvk{k} - \boundvk{k}^+\|_2 \to 0$.
	Combining \cref{eq:pproj_reltol} with the triangle inequality, we get
	\begin{equation*}
		\|\optvk{k} - \boundvk{k}^-\|_2
		\leq
		\|\optvk{k} - \boundvk{k}^+\|_2 + \rho\|\optvk{k} - \boundvk{k}^-\|_2
	\end{equation*}
	and hence
	\begin{equation*}
		\|\optvk{k} - \boundvk{k}^-\|_2
		\leq
		\frac{\|\optvk{k} - \boundvk{k}^+\|_2}{1 - \rho}
		\to 0.
	\end{equation*}
	Using \cref{eq:cutatvertex} once again, we get $0 \leq g(\boundvk{k}^+) = l_k(\boundvk{k}^+) \leq t_k^+\, l_k(\optvk{k}) \leq l_k(\optvk{k})$, so $g(\boundvk{k}^+) \to 0$.
	For a subsequence $\optvk{k_q} \to \optvacc$, we also have $\boundvk{k_q}^+ \to \optvacc$, so we can pass to the limit
	\begin{equation*}
		g(\optvacc) = \lim_{q \to \infty} g(\boundvk{k_q}^+) = 0,
	\end{equation*}
	so $\optvacc \in \feasibleset$.
	By \cref{eq:OAlb}, $f(\optvk{k_q}) = \OAlbk{k_q} \leq \min_{x \in \feasibleset} f(x)$. 
	Together with the continuity of $f$, we get
	\begin{equation*}
		\min_{x \in \feasibleset} f(x)
		\leq
		f(\optvacc)
		=
		\lim_{q\to \infty} f(\optvk{k_q})
		\leq
		\min_{x \in \feasibleset} f(x),
	\end{equation*}
	so $\optvacc$ solves \cref{eq:OAproblem}.
	For (iii), note that by \cref{eq:OAub} and \cref{eq:OAlb},
	\begin{equation*}
		0 \leq \OAubk{k} - \OAlbk{k} \leq f(\boundvk{k}^-) - f(\optvk{k}).
	\end{equation*}
	Since both $\boundvk{k}^-$ and $\optvk{k}$ lie in $\polk{0}$, $f$ is continuous on the compact set $\polk{0}$ and hence uniformly continuous there, we get $f(\boundvk{k}^-) - f(\optvk{k}) \to 0$, \ie $\OAubk{k} - \OAlbk{k} \to 0$.
	Since $\OAlbk{k} \leq \min_{x \in \feasibleset} f(x) \leq \OAubk{k}$, this gives $f(\bestxfeasiblek{k}) = \OAubk{k} \to \min_{x \in \feasibleset} f(x)$.
	To prove (iv), for $\optthreshold > 0$, (iii) gives $\OAubk{k} - \OAlbk{k} \leq \optthreshold$ for some $k$.
	Then we have $\bestxfeasiblek{k} \in \feasibleset$ and, by \cref{eq:OAlb}, $f(\bestxfeasiblek{k}) = \OAubk{k} \leq \OAlbk{k} + \optthreshold \leq \min_{x \in \feasibleset} f(x) + \optthreshold$.
\end{proof}
This yields \cref{algo:OA} for approximating solutions of \cref{eq:OAproblem} (cf. Section 6.3 in \cite{tuyConvexAnalysisGlobal2016}).
\begin{algorithm}[H]
	\caption{Outer Approximation}\label{algo:OA}
	\KwIn{Concave function $f$, convex function $g$, a method computing a subgradient of $g$, initial polytope $\polk{0}$, initial inner point $\innerpointk{0} \in \polk{0}$ with $g(\innerpointk{0}) \leq -\eta < 0$, step weight $\omega \in (0,1]$, tolerances $\optthreshold > 0$, $\rho \in (0,1)$.}
	\KwOut{Approximate solution $\optx$}
	
	$k=0$\\
	$\OAubk{-1} = +\infty$
	
	\While{true}{
		Enumerate all vertices $\vertk^1, \dots, \vertk^\numvertices$ of $\polk{k}$  \\
		\mbox{}Choose a vertex $\optvk{k}$ with $f(\optvk{k}) = \min_{i = 1,\dots,\numvertices} f(\vertk^i)$\\
		\If{$g(\optvk{k}) \leq 0$}{
		\Return $\optx = \optvk{k}$\\
		}
		$\OAlbk{k} = f(\optvk{k})$\\
		Compute $\boundvk{k}^-$, $\boundvk{k}^+$ by bracketing \cref{eq:pprojection} with inner point $\innerpointk{k}$ and relative tolerance $\rho$\\
		\eIf{$f(\boundvk{k}^-) < \OAubk{k-1}$}
		{$\OAubk{k} = f(\boundvk{k}^-)$\\
			$\bestxfeasiblek{k} = \boundvk{k}^-$\\
		Compute inner point update $\innerpointk{k+1}$ according to \cref{eq:innerpointupdate}
		}
		{$\OAubk{k} = \OAubk{k-1}$\\
			$\bestxfeasiblek{k} = \bestxfeasiblek{k-1}$\\
			$\innerpointk{k+1} = \innerpointk{k}$}
		\If{$\OAubk{k} - \OAlbk{k} \leq \optthreshold$}{
			\Return $\optx = \bestxfeasiblek{k}$\\
		}
		Calculate $\subgradient \in \partial g(\boundvk{k}^+)$\\
		$l_k(x) = \subgradient^T(x - \boundvk{k}^+) + g(\boundvk{k}^+)$\\
		$\polk{k+1}= \polka \cap \{x: l_k(x) \leq 0\}$\\
		$k = k + 1$\\
	}
\end{algorithm}

\newpage

\section{Dimension reduction using a concave variational autoencoder}\label{sec:cvae}

A major drawback of the OA algorithm is the uncontrolled growth of the vertex set.
However, the growth of the vertex set depends on the polytope's ambient dimension.
To keep OA tractable, we introduce a dimension reduction step: 
For data in $[a,b]^\numpixels$, our goal is to find a parametrization $\decoder: \R^\latentdimension \to \R^\numpixels$ with $\latentdimension \ll \numpixels$ and solve the dimension reduced problem
\begin{equation}\label{eq:DROAproblem}
	\frac{1}{\ntddimension}\trace{\Ydelta -\ntd(\decoder(p))} \rightarrow \min ! \quad  \st \quad p \in \polk{0}, \quad  \ntd(\decoder(p)) \semdefleq \Ydelta, \tag{\ensuremath{P_{DR}}}
\end{equation}
where $\polk{0}$ is a compact convex polytope in $\R^\latentdimension$.
In order for \cref{eq:DROAproblem} to fit into \cref{eq:OAproblem}, we require $\decoder$ to be continuous, componentwise concave and strictly positive on $\polk{0}$.
The function $\ntd \circ \decoder$ is well defined on $D := \{p \in \R^\latentdimension: \decoder(p) \in \R^\numpixels_{>0}\}$.
This set is open by continuity and convex by concavity of $\decoder$, and it contains $\polk{0}$.
If the feasible set is nonempty, compactness of $\polk{0}$ and continuity of $\ntd \circ \decoder$ guarantee the existence of a solution of \mbox{\cref{eq:DROAproblem}}.
Under these assumptions, we define $f,g:D\to \R$ as
\begin{equation}\label{eq:OADRfgdef}
	f(p) := \frac{1}{\ntddimension}\trace{\Ydelta -\ntd(\decoder(p))}, 
	\quad  g(p) := \lambda_{\max}(\ntd(\decoder(p)) - \Ydelta).
\end{equation}
We emphasize that \cref{eq:concavecalderon} and the dimension reduced problem \cref{eq:DROAproblem} are not equivalent: First we drop the box constraint $x \in [a,b]^\numpixels$. In case of the upper box constraints $\decoder_i(p) \leq b$, $i = 1,\dots,\numpixels$ this cannot be avoided, since they no longer define a convex set for nonlinear concave $\decoder$.
Moreover, $\truesolution \notin \decoder(\polk{0})$ in general and the $\optthreshold$-optimality guarantee concerns the objective value of \cref{eq:DROAproblem}.
If $\Ydelta = \Yhat$ and $\truesolution = \decoder(\truelatent)$ for some $\truelatent \in \polk{0}$, then $\truelatent$ is feasible and the optimal value is zero. 
At any feasible $\optthreshold$-optimal $p$, the residual is positive semidefinite, so $\|\Yhat - \ntd(\decoder(p))\|_F \leq \trace{\Yhat - \ntd(\decoder(p))} \leq \ntddimension\optthreshold$.
To ensure that this model error is small for complex data, the parametrization $\decoder$ has to be sufficiently expressive, which suggests a nonlinear learning-based method.
Autoencoders are a special kind of neural network that can be trained to find lower-dimensional representations of data sets.
They accomplish this with two networks, the encoder $\encoder: \R^\numpixels \to \R^\latentdimension$ and the decoder $\decoder: \R^\latentdimension \to \R^\numpixels$.
The networks are then trained to approximately satisfy $\decoder(\encoder(x)) = x$ for all images $x$ of the data set using a suitable loss function. 
After successful training, $\encoder$ and $\decoder$ can be used separately to encode and decode the data.
In this simple setup, nothing prevents the network from learning fixed codes for all data points.
Variational Autoencoders \cite{kingmaAutoEncodingVariationalBayes2014} avoid this exact behavior by treating latent representations as probability distributions with learnable parameters.
In the canonical formulation, the encoder maps a sample $x$ to two vectors $\encoder(x) = \left(\mu_\encoder, \sigma_\encoder\right) \in \R^{2\latentdimension}$ which are then used to sample the encoding $\xi$ from the latent distribution
\begin{equation*}
	\xi
	\sim
	\normald(\mu_\encoder, \Sigma_\encoder),
	\qquad
	\Sigma_\encoder :=
	\operatorname{diag}\bigl(\sigma_{\encoder,1}^2, \dots, \sigma_{\encoder,\latentdimension}^2\bigr)
	\in \R^{\latentdimension \times \latentdimension}.
\end{equation*}
Typically, the encoder outputs the $\log$ of the variance, to avoid a positivity constraint on $\sigma_\encoder$.
Under standard assumptions, variational inference provides a tractable lower bound for the log-likelihood, called the Evidence Lower Bound (ELBO). 
In this case maximizing the ELBO amounts to minimizing the sum of two terms, the squared reconstruction error
\begin{equation*}
	\mathcal{L}_2(x) = \| x - \decoder(\xi) \|_2^2
\end{equation*}
evaluated at a sampled encoding $\xi$ and acting as a simple data fidelity term, and the regularizing expression
\begin{align*}
	\mathcal{L}_{\mathrm{KL}}(x)
	&=
	D_{\mathrm{KL}} \bigl( \normald(\mu_\encoder(x), \Sigma_\encoder(x)) \,\big\|\, \normald(0,I) \bigr) \\
	&= 
	\frac{1}{2}
	\sum_{i=1}^{\latentdimension}
	\left(
	\mu_{\phi,i}(x)^2
	+
	\sigma_{\phi,i}(x)^2
	-
	\log\left(\sigma_{\phi,i}(x)^2\right)
	-
	1
	\right).
\end{align*}
The Kullback--Leibler divergence $D_{\mathrm{KL}}$ penalizes deviations of the latent distribution from a standard Gaussian prior and diverges as any component of $\sigma_\encoder$ tends to zero.
Once training is finished, $\mu_\phi(x)$ can be used as a deterministic encoding of $x$, which, by abuse of notation, we also denote by $\encoder(x)$.

In order for \cref{eq:DROAproblem} to still fit into the GCP framework and OA to be applicable, we need an architecture that ensures the following:
\begin{enumerate}[(i)]
	\item The function $\ntd \circ \decoder$ is convex.
	\item We have access to at least one uniformly strictly feasible point $\innerpointk{0} \in \polk{0}$, \ie $g(\innerpointk{0}) \leq -\eta$ for some $\eta > 0$.
	\item All encodings lie in a latent polytope $\polk{0}$.
	\item The decoder is strictly positive on $\polk{0}$, \ie $\decoder(\polk{0}) \subset \R^\numpixels_{>0}$.
\end{enumerate}
\smallskip
Monotonicity and convexity of the Neumann-to-Dirichlet operator $\ntd$ imply that (i) holds if $\decoder$ is a concave function.
Equivalently, we can use a convex network $\decoder_+$ and set $\decoder := - \decoder_+$.
For most neural networks, convexity can be guaranteed by choosing convex, non-decreasing activation functions and constraining the weights of affine transformations from the second layer onwards to be non-negative \cite{amosInputConvexNeural2017,sivaprasadCuriousCaseConvex2021}.
This can simply be achieved by projecting weights onto $\R_+$ after each training iteration.
To address (ii), we separate the $\latentdimension$ decoder inputs into $\latentdimension - 1$ shape variables $z\in \R^{\latentdimension-1}$ and a background coordinate $\lift \in \R$, by setting
\begin{equation*}
	\decoder(z,\lift) := -\decoder_+(z) + \lift \mathbbm{1}, \quad \mathbbm{1} := (1,\dots,1)^T \in \R^\numpixels,
\end{equation*}
which is concave in $(z,\lift)$, since $\lift$ enters linearly.
During training, the encoder sets $\lift = a$ for every image, so the network $-\decoder_+$ learns the deviation from the constant background.
After training, monotonicity of $\ntd$ gives us access to a strictly feasible point: 
Since $\Ydelta \in \symmpd^\numelectrodes$, we can fix $0 < \eta < \lambda_{\min}(\Ydelta)$ and choose
\begin{equation*}
	c := \frac{\lambda_{\max}(\ntd(\mathbbm{1}))}{\lambda_{\min}(\Ydelta) - \eta}.
\end{equation*}
For a fixed $z_0$, we pick $\lift_0 \geq a$ large enough, so that $\decoder(z_0, \lift_0) \geq c\mathbbm{1}$. Monotonicity and homogeneity of $\ntd$ then yield
\begin{equation}\label{eq:analyticalinnerpoint}
	\ntd(\decoder(z_0, \lift_0)) 
	\semdefleq
	\ntd(c \mathbbm{1})
	=
	\frac{1}{c}\,\ntd(\mathbbm{1})
	\semdefleq
	\frac{\lambda_{\max}(\ntd(\mathbbm{1}))}{c}\, I
	=
	\bigl(\lambda_{\min}(\Ydelta) - \eta\bigr) I
	\semdefleq
	\Ydelta - \eta I,
\end{equation} 
so $\innerpointk{0} := (z_0, \lift_0)$ satisfies $g(\innerpointk{0}) = \lambda_{\max}\bigl(\ntd(\decoder(\innerpointk{0})) - \Ydelta\bigr) \leq -\eta$.
While this shows that a suitable lift always exists, this bound is very conservative.
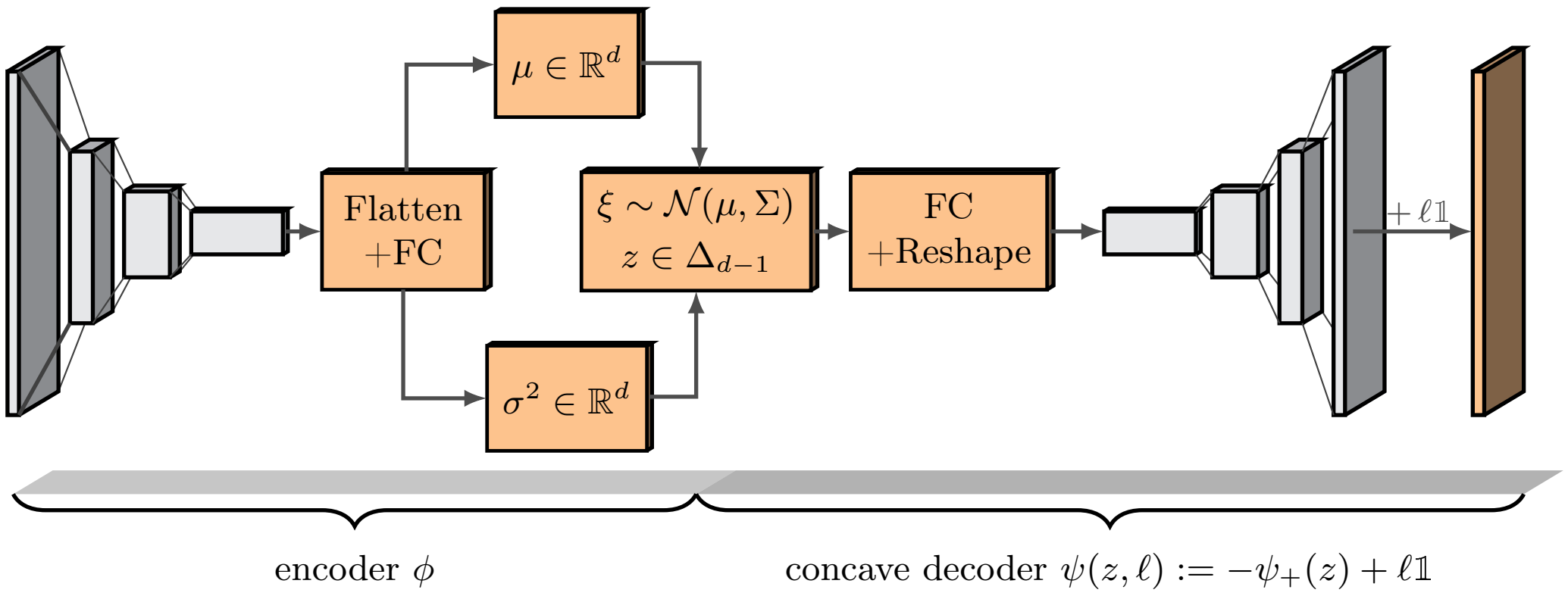
\begin{figure}[tbp]
	\begin{center}
		\noindent\definecolor{cvaeorange}{rgb}{0.992,0.764,0.552}%

\newcommand{\depthvec}{0.115}%
\newcommand{\drawcuboid}[6]{%
  \begin{scope}[shift={(#1,#2)}]%
    \def\w{#3}\def\h{#4}\def\d{#5}%
    \colorlet{cbfront}{#6}%
    \colorlet{cbtop}{cbfront!70!black}%
    \colorlet{cbside}{cbfront!50!black}%
    \pgfmathsetmacro{\dx}{\d*\depthvec}%
    \pgfmathsetmacro{\dy}{\d*\depthvec*0.6}%
    \fill[cbtop]  (0,\h) -- (\dx,\h+\dy) -- (\w+\dx,\h+\dy) -- (\w,\h) -- cycle;%
    \fill[cbside] (\w,0) -- (\w+\dx,\dy) -- (\w+\dx,\h+\dy) -- (\w,\h) -- cycle;%
    \fill[cbfront] (0,0) rectangle (\w,\h);%
    \draw[black, line width=1pt] (0,0) rectangle (\w,\h);%
    \draw[black, line width=1pt] (0,\h) -- (\dx,\h+\dy) -- (\w+\dx,\h+\dy) -- (\w,\h);%
    \draw[black, line width=1pt] (\w,0) -- (\w+\dx,\dy) -- (\w+\dx,\h+\dy);%
  \end{scope}%
}%

\newcommand{\alignY}{0.8}%
\newcommand{\ptpercm}{28.452756}%
\makeatletter%
\newcommand{\cuboidA}[7]{%
  \pgfpointanchor{#2}{east}%
  \pgfmathsetmacro{\prevx}{\pgf@x/\ptpercm}%
  \pgfmathsetmacro{\X}{\prevx + (#3)}%
  \pgfmathsetmacro{\dxc}{(#6)*\depthvec}%
  \pgfmathsetmacro{\dyc}{(#6)*\depthvec*0.6}%
  \pgfmathsetmacro{\Yc}{\alignY - (#5)/2 - \dyc/2}%
  \drawcuboid{\X}{\Yc}{#4}{#5}{#6}{#7}%
  \pgfmathsetmacro{\Xout}{\X + (#4) + \dxc}%
  \pgfmathsetmacro{\Xbot}{\X + (#4)/2}%
  \pgfmathsetmacro{\Xtop}{\X + (#4)/2 + \dxc/2}%
  \pgfmathsetmacro{\Ytop}{\Yc + (#5) + \dyc}%
  \coordinate (#1-in)     at (\X, \alignY);%
  \coordinate (#1-out)    at (\Xout, \alignY);%
  \coordinate (#1-bottom) at (\Xbot, \Yc);%
  \coordinate (#1-top)    at (\Xtop, \Ytop);%
  \pgfmathsetmacro{\XfL}{\X}%
  \pgfmathsetmacro{\XfR}{\X + (#4)}%
  \pgfmathsetmacro{\XbL}{\X + \dxc}%
  \pgfmathsetmacro{\XbR}{\X + (#4) + \dxc}%
  \pgfmathsetmacro{\YfB}{\Yc}%
  \pgfmathsetmacro{\YfT}{\Yc + (#5)}%
  \pgfmathsetmacro{\YbB}{\Yc + \dyc}%
  \pgfmathsetmacro{\YbT}{\Yc + (#5) + \dyc}%
  \coordinate (#1-FBL) at (\XfL, \YfB);%
  \coordinate (#1-FBR) at (\XfR, \YfB);%
  \coordinate (#1-FTR) at (\XfR, \YfT);%
  \coordinate (#1-FTL) at (\XfL, \YfT);%
  \coordinate (#1-BBL) at (\XbL, \YbB);%
  \coordinate (#1-BBR) at (\XbR, \YbB);%
  \coordinate (#1-BTR) at (\XbR, \YbT);%
  \coordinate (#1-BTL) at (\XbL, \YbT);%
}%

\newcommand{\cuboidOverlay}[3]{%
	\pgfpointanchor{#1}{west}%
	\pgfmathsetmacro{\nXw}{\pgf@x/\ptpercm}%
	\pgfpointanchor{#1}{south}%
	\pgfmathsetmacro{\nYs}{\pgf@y/\ptpercm}%
	\pgfpointanchor{#1}{east}%
	\pgfmathsetmacro{\nXe}{\pgf@x/\ptpercm}%
	\pgfpointanchor{#1}{north}%
	\pgfmathsetmacro{\nYn}{\pgf@y/\ptpercm}%
	\pgfmathsetmacro{\nW}{\nXe-\nXw}%
	\pgfmathsetmacro{\nH}{\nYn-\nYs}%
	\begin{pgfonlayer}{background}%
		\drawcuboid{\nXw}{\nYs}{\nW}{\nH}{#2}{#3}%
	\end{pgfonlayer}%
}%
\makeatother%

\newcommand{\connectcuboids}[2]{%
	\draw[black!75] (#1-FBR) -- (#2-FBL);%
	\draw[black!75] (#1-FTR) -- (#2-FTL);%
	\begin{pgfonlayer}{background}%
 		\draw[black!75] (#1-BBR) -- (#2-BBL);%
		\draw[black!75] (#1-BTR) -- (#2-BTL);%
	\end{pgfonlayer}%
}%

\newcommand{\gapNum}{.25}%
\newcommand{\gapLen}{.25cm}%

\begin{tikzpicture}[
  >=Latex,
  line width=1pt, %
  every node/.style={font=\footnotesize},
  arrow/.style={-{Latex[length=2mm]}, line width=1pt, black!70},
  lbl/.style={font=\footnotesize, align=center, overlay}, %
]

\coordinate (origin) at (0,0);

\cuboidA{inp}{origin}{0}   {0.1}{3}{3}{gray!20}
\cuboidA{c1} {inp-out}{0.1}{0.2}{1.5}{1.5}{gray!20}
\cuboidA{c2} {c1-out} {0.1}{0.4}{0.75}{0.75}{gray!20}
\cuboidA{c3} {c2-out} {0.1}{0.8}{0.375}{0.375}{gray!20}

\node[lbl, below=0.3cm of inp-bottom] (lbl-inp) {};%
\node[lbl, below=0.3cm of c1-bottom]  (lbl-c1) {};%
\node[lbl, below=0.3cm of c2-bottom]  (lbl-c2) {};%
\node[lbl, below=0.3cm of c3-bottom]  (lbl-c3) {}; %

\connectcuboids{inp}{c1}
\connectcuboids{c1}{c2}
\connectcuboids{c2}{c3}

\newcommand{\fcZgap}{.85cm} %

\node[draw, minimum width=1.4cm, minimum height=1cm,
fill=cvaeorange, align=center, right=.3cm of c3-out] (fc) {Flatten\\+FC};
\cuboidOverlay{fc}{0.5}{cvaeorange}

\node[draw, minimum size=1.0cm, fill=cvaeorange, align=center, right=\fcZgap of fc] (z) {$\xi\sim \mathcal{N}(\mu, \Sigma)$\\[2pt] $z \in \Delta_{d-1}$};
\cuboidOverlay{z}{0.5}{cvaeorange}
\coordinate (fcz-mid) at ($(fc.east)!0.85!(z.west)$);

\node[draw, minimum size=0.9cm, fill=cvaeorange, above=1cm of fcz-mid] (mu) {$\mu \in \R^{d}$};
\cuboidOverlay{mu}{0.4}{cvaeorange}
\node[draw, minimum size=0.9cm, fill=cvaeorange, below=1cm of fcz-mid] (sigma) {$\sigma^2 \in \R^{d}$};
\cuboidOverlay{sigma}{0.4}{cvaeorange}

\pgfmathsetmacro{\fcDX}{0.5*\depthvec/2}     %
\pgfmathsetmacro{\fcDY}{0.5*\depthvec*0.6/2} %
\pgfmathsetmacro{\muDX}{0.4*\depthvec/2}     %
\pgfmathsetmacro{\muDY}{0.4*\depthvec*0.6/2} %
\pgfmathsetmacro{\sigDX}{0.4*\depthvec/2}    %
\pgfmathsetmacro{\sigDY}{0.4*\depthvec*0.6/2}%
\pgfmathsetmacro{\zDX}{0.5*\depthvec/2}      %
\pgfmathsetmacro{\zDY}{0.5*\depthvec*0.6/2}  %

\pgfmathsetmacro{\cThreeDX}{0.375*\depthvec/2} %

\draw[arrow] ([xshift=-\cThreeDX cm]c3-out) -- (fc.west);

\draw[arrow] ([xshift=\fcDX cm,yshift=\fcDY cm]fc.north) |- node[midway, sloped, above, xshift=-0.2cm, yshift=0pt, fill=white, inner sep=1pt] {} (mu.west);
\draw[arrow] (fc.south) |- node[midway, sloped, below, xshift=-0.2cm, yshift=0pt, fill=white, inner sep=1pt] {}(sigma.west);
\draw[arrow] ([xshift=\muDX cm,yshift=\muDY cm]mu.east) -| ([xshift=\zDX cm,yshift=\zDY cm]z.north);
\draw[arrow] ([xshift=\sigDX cm,yshift=\sigDY cm]sigma.east) -| (z.south);

\node[draw, minimum width=1.4cm, minimum height=1cm,
      fill=cvaeorange, align=center, right=.35cm of z] (fc2) {FC\\+Reshape};
\cuboidOverlay{fc2}{0.5}{cvaeorange}

\draw[arrow] ([xshift=\zDX cm]z.east) -- (fc2.west);

\coordinate (fc2-out) at (fc2.east);

\cuboidA{d1} {fc2-out}{.5}{0.8}{0.375}{0.375}{gray!20}
\cuboidA{d2} {d1-out}{.1}{0.4}{0.75}{0.75}{gray!20}
\cuboidA{d3} {d2-out}{.1}{0.2}{1.5}{1.5}{gray!20}
\cuboidA{outp}{d3-out}{.1}{0.1}{3}{3}{gray!20}

\cuboidA{bg}{outp-out}{0.77}{0.1}{3}{3}{cvaeorange}
\draw[arrow] ([xshift=-0.275cm]outp-out) -- node[pos=0.61, above, inner sep=1pt, font=\scriptsize, xshift=-0.06cm] {$+\,\lift\mathbbm{1}$} (bg-in);

\node[lbl, below=0.3cm of d1-bottom]  (lbl-d1){};%
\node[lbl, below=0.3cm of d2-bottom]  (lbl-d2){}; %
\node[lbl, below=0.3cm of d3-bottom]  (lbl-d3){}; %
\coordinate (lbl-outp-anchor) at (bg-BBR |- bg-bottom);
\node[lbl, below=0.3cm of lbl-outp-anchor] (lbl-outp) {};%

\draw[arrow] ([xshift=\zDX cm]fc2.east)-- (d1-in);

\connectcuboids{d1}{d2}
\connectcuboids{d2}{d3}
\connectcuboids{d3}{outp}

\node[overlay, dashed, inner xsep=0.5cm, inner ysep=0.4cm,
      fit=(inp-in)(inp-top)(inp-bottom)
          (c1-top)(c1-bottom)
          (c2-top)(c2-bottom)
          (c3-out)(c3-top)(c3-bottom)
          (lbl-inp)(lbl-c1)(lbl-c2)(lbl-c3)] (encbox) {};

\node[overlay, dashed, inner xsep=0.5cm, inner ysep=0.4cm,
      fit=(d1-in)(d1-top)(d1-bottom)
          (d2-top)(d2-bottom)
          (d3-top)(d3-bottom)
          (outp-top)(outp-bottom)(bg-out)(bg-top)(bg-bottom)
          (lbl-d1)(lbl-d2)(lbl-d3)(lbl-outp)] (decbox) {};

\coordinate (brace-row) at ($(lbl-inp.south) + (0,-0.1cm)$);

\coordinate (brace-left)  at (inp-bottom |- brace-row);
\coordinate (brace-mid)   at (z          |- brace-row);
\coordinate (brace-right) at (bg-BBR     |- brace-row);

\draw[decorate, decoration={brace, amplitude=8pt, mirror}, line width=1pt]
(brace-left) -- (brace-mid) node[midway, anchor=base, yshift=-0.75cm] {encoder $\phi$};
\draw[decorate, decoration={brace, amplitude=8pt, mirror}, line width=1pt]
(brace-mid) -- (brace-right) node[midway, anchor=base, yshift=-0.75cm] {concave decoder $\psi(z,\lift) := -\psi_+(z) + \lift\mathbbm{1}$};

\newcommand{\floorGap}{.0cm}  %
\newcommand{\floorDepth}{3}    %
\pgfmathsetmacro{\floorDX}{\floorDepth*\depthvec}
\pgfmathsetmacro{\floorDY}{\floorDepth*\depthvec*0.6}

\coordinate (floor-row) at ($(brace-row) - (0,\floorGap)$);
\coordinate (floor-FL) at (inp-bottom |- floor-row);
\coordinate (floor-FM) at (z          |- floor-row);
\coordinate (floor-FR) at (bg-BBR     |- floor-row);
\coordinate (floor-BL) at ($(floor-FL)+(\floorDX,\floorDY)$);
\coordinate (floor-BM) at ($(floor-FM)+(\floorDX,\floorDY)$);
\coordinate (floor-BR) at ($(floor-FR)+(\floorDX,\floorDY)$);

\begin{pgfonlayer}{background}
	\fill[black!30, fill opacity=0.75] (floor-FL) -- (floor-FM) -- (floor-BM) -- (floor-BL) -- cycle;
	\fill[black!40, fill opacity=0.75] (floor-FM) -- (floor-FR) -- (floor-BR) -- (floor-BM) -- cycle;
\end{pgfonlayer}

\end{tikzpicture}%
\unskip
	\end{center}
	\caption[Architecture of the concave convolutional Variational Autoencoder]{Architecture of the concave convolutional Variational Autoencoder used for dimension reduction.
		The encoder $\encoder$ (left) compresses the input image and outputs the mean $\mu \in \R^{\latentdimension}$ and variance $\sigma^2 \in \R^{\latentdimension}$;
		the latent sample is drawn as $\xi \sim \normald(\mu, \Sigma)$ with $\Sigma$ the diagonal matrix with entries $\sigma_i^2$ and mapped to the simplex taking the first $\latentdimension-1$ entries $z$ of $\softmax(\xi)$, so that $z \in \Delta_{\latentdimension-1}$.
		The decoder $\decoder$ uses convex activations, non-negative weights from the second layer onwards and flips the sign of the output to guarantee concavity.
		The model has a background shift parameter $\lift$ which is added to each output pixel ($\lift = a$ during training), giving a strictly feasible point for sufficiently large $\lift$.
		Both networks are trained jointly to minimize $\mathcal{L}(x) = \mathcal{L}_2 + \beta_1 \mathcal{L}_{\mathrm{KL}} + \beta_2 \mathcal{L}_+$. 
		Here $\mathcal{L}_2$ denotes the standard data fidelity loss and $\mathcal{L}_{\mathrm{KL}}$ is the KL-divergence from the Gaussian encoding to the prior.
		The term $\mathcal{L}_+$ penalizes violations of the positivity margin at the simplex vertices.}\label{fig:cvaearchitecture}
\end{figure}
For (iii), we restrict the shape variables to the simplex
\begin{equation*}
	\Delta_{\latentdimension-1} 
	:= 
	\left \{z \in \R^{\latentdimension-1} : z \geq 0, \ \sum_{i=1}^{{\latentdimension-1}} z_i \leq 1
	\right\},
\end{equation*}
which has the $\latentdimension$ vertices $e_1, \dots, e_{\latentdimension-1}$ and $0$.
We accomplish this by computing the Gaussian encodings as before, but with outputs in $\R^{\latentdimension}$, \ie 
\begin{equation*}
	\xi \sim \normald(\mu_\encoder, \Sigma_\encoder), \quad
	\mu_{\encoder}, \sigma_{\encoder} \in \R^{\latentdimension}.
\end{equation*} 
This is then followed by the nonlinear transformation
\begin{equation*}
	\softmax(\xi) := \biggl(\frac{e^{\xi_i}}{\sum_{j=1}^{\latentdimension} e^{\xi_j}}\biggr)_{i=1}^{\latentdimension} \in \R^{\latentdimension}.
\end{equation*}
Since the entries of $\softmax(\xi)$ are barycentric coordinates of $\Delta_{\latentdimension-1}$, we drop the last entry corresponding to the vertex $0$.
The shape variable $z$ then consists of the first $\latentdimension-1$ entries of $\softmax(\xi)$.
For this architecture, the deterministic code $\encoder(x)$ is obtained by applying this transformation to $\mu_\encoder(x)$ and appending $\lift = a$.
The KL term is evaluated before $\softmax$, \ie it acts on the Gaussian encoding $\xi$.
Together with an admissible lift $\lift_0$, \ie $g(z_0, \lift_0) \leq -\eta$, we set $\polk{0}:= \Delta_{\latentdimension-1} \times [a,\lift_0]$ as our initial polytope.
Finally, to evaluate $\ntd$, we need to ensure (iv), \ie $\decoder(\polk{0}) \subset \R^\numpixels_{>0}$.
Since $\decoder_i(z, \cdot)$ is strictly monotonically increasing in $\lift$, we only need to consider the base case $\lift = a$.
For this, we once again exploit concavity: each component function $\decoder_i(\cdot, a)$ attains its minimum over $\Delta_{\latentdimension-1}$ at a vertex.
Whenever we can ensure positivity on all vertices, we thus have positivity on all of $\polk{0}$ and since $\polk{k} \subset \polk{0}$ for all $k$, all evaluations of the Neumann-to-Dirichlet map are well defined.
We encourage positivity by adding a loss term penalizing values below a margin $\margin > 0$ on the vertices of $\Delta_{\latentdimension-1}$, namely
\begin{equation*}
	\mathcal{L}_{+}
	:=
	\frac{1}{\numpixels\latentdimension}
	\sum_{i=1}^{\numpixels}
	\left(
	\max\{0, \margin - \decoder_i(0, a)\}
	+
	\sum_{k=1}^{\latentdimension-1} \max\{0, \margin - \decoder_i(e_k, a)\}
	\right).
\end{equation*}
The encoder and the concave decoder are trained jointly on the combined loss $\mathcal{L} = \mathcal{L}_2 + \beta_1 \mathcal{L}_{\mathrm{KL}} + \beta_2 \mathcal{L}_+$, see \cref{fig:cvaearchitecture}.
After training, this can be checked by verifying that all components of the decoder output are positive at every vertex of $\Delta_{\latentdimension-1}$ for $\lift = a$.
\section{Numerical experiments}\label{sec:experiments}

\begin{figure}[tbp]
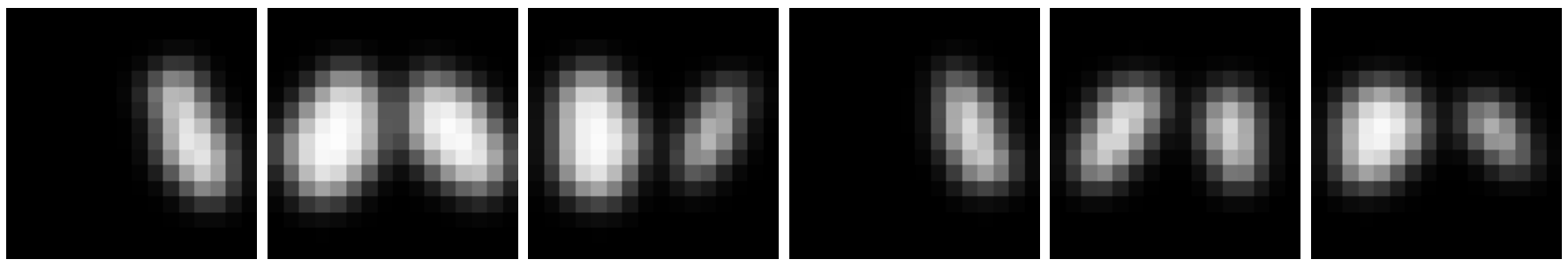

	\centering
	\begin{subfigure}{0.75\textwidth}
				\input{fig_4a_random_samples_grid_tikz.tex}
		\caption{Random samples from the test data set}
		\label{fig:cvaesummary:samples}
	\end{subfigure}\\
	\begin{subfigure}{0.75\textwidth}
				\input{fig_4b_convex_combination_tikz.tex}
		\caption{Decoded latent convex combination $\decoder(t\,\encoder(x_{299}) + (1-t)\,\encoder(x_{285}))$}
		\label{fig:cvaesummary:convcomb}
	\end{subfigure}\\
	\begin{subfigure}{0.75\textwidth}
				\input{fig_4c_reconstruction_grid_tikz.tex}
		\caption{Random test samples $\truesolution$ (top) and their CVAE reconstructions $\decoder(\encoder(\truesolution))$ (bottom)}
		\label{fig:cvaesummary:recon}
	\end{subfigure}
	\caption{Overview of the Concave Variational Autoencoder (CVAE) and the toy data set (a).
		The CVAE learns meaningful representations (b) and is able to approximate unseen data to a reasonable accuracy (c).}
	\label{fig:cvaesummary}
\end{figure}

\begin{figure}[tbhp]
	\centering
	\begin{subfigure}{\textwidth}
		\centering
				\input{jacobian_spectrum.pgf}
		\caption{Singular values of the Jacobians of $\ntd$ with respect to $x$ (left) and of $\ntd \circ \decoder$ with respect to $p = (z,\lift)$ (right) for $50$ random samples each.
		Shaded area indicates minimum and maximum.}
		\label{fig:jacobianspectrum}
	\end{subfigure}\\[1em]
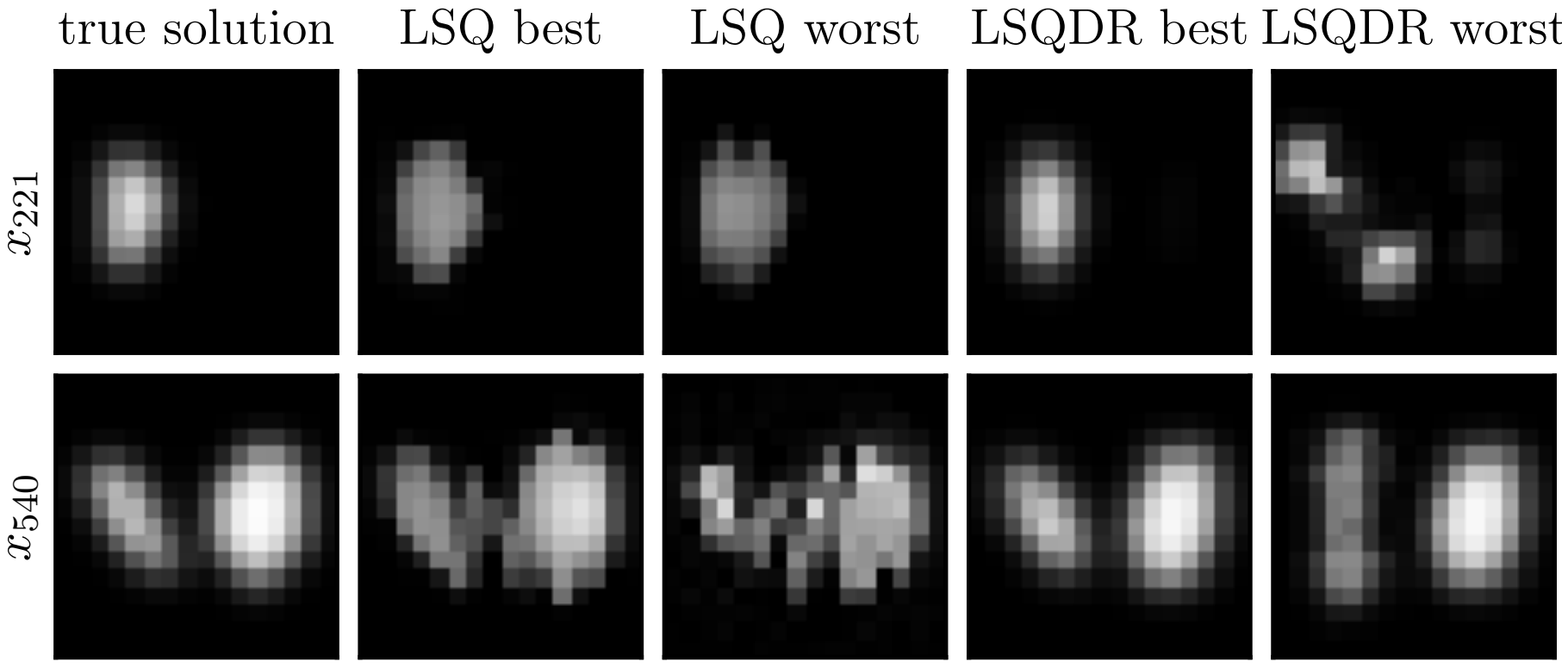
	\begin{subfigure}{\textwidth}
		\centering
				\input{best_worst_noise0.pgf}
		\caption{Reconstructions of local optimizer (TRR) applied to \cref{eq:lsq} and \cref{eq:lsqdr} without noise ($\relnoise = 0$).}
		\label{fig:bestworstnoise0}
	\end{subfigure}\\[1em]
	\begin{subfigure}{\textwidth}
		\centering
				\input{best_worst_eps0.01.pgf}
		\caption{Same as \cref{fig:bestworstnoise0}, but with $\relnoise = 0.01$.}
		\label{fig:bestworst}
	\end{subfigure}
	\caption{Local least-squares reconstructions.
	Best and worst runs of several starts of the local methods, picked by relative $\| \cdot \|_2$ error of the final images.}\label{fig:jacobianbestworst}
\end{figure}

\begin{figure}[tbhp]
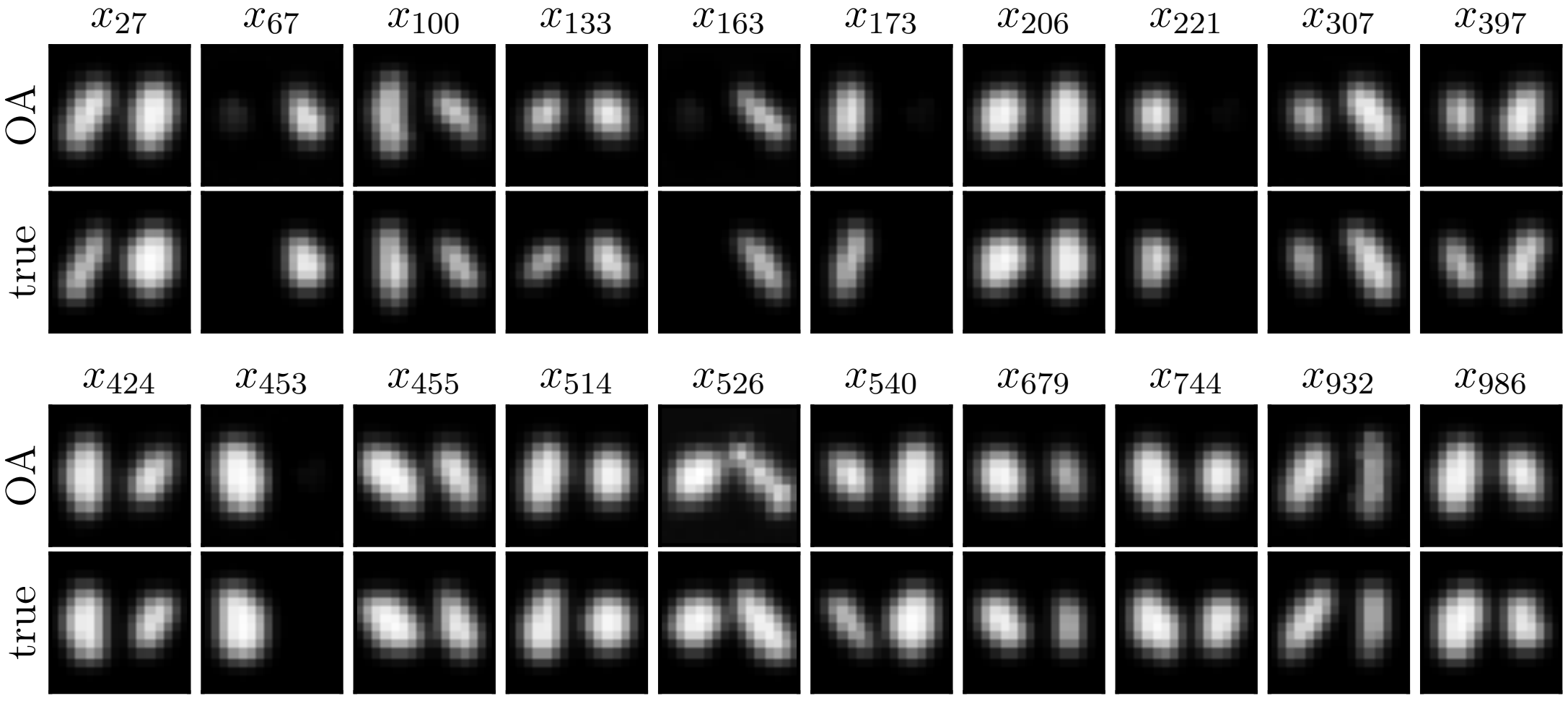

	\centering
	\begin{subfigure}{\textwidth}
		\centering
		\input{convergence_histories_rel0.pgf}
		\caption{
			Convergence of \cref{algo:OA} for $20$ test images ($\optthreshold = 10^{-5}$) without noise ($\relnoise = 0$): gap between upper bound $\OAubk{k}$ and lower bound $\OAlbk{k}$ (left) and number of vertices (right).
		}
	\end{subfigure}\\[1em]
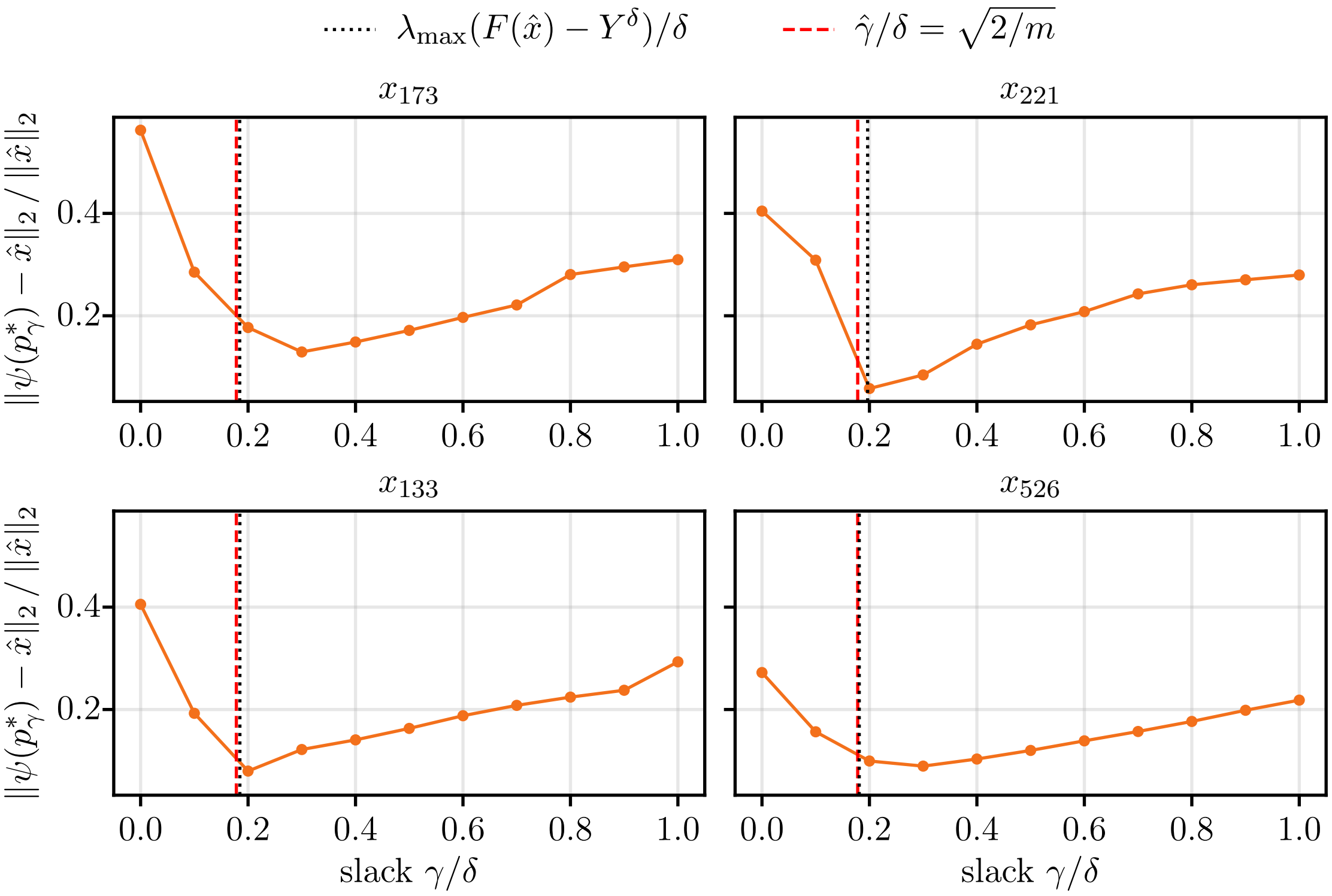
	\begin{subfigure}{\textwidth}
		\centering
				\input{oa_overview_rel0.pgf}
		\caption{Reconstructions (OA) and true solutions without noise.}
	\end{subfigure}\\[1em]
	\caption{Overview of OA applied to $20$ test images with no measurement noise.
	Runtimes vary greatly between samples, while the number of vertices grows faster than linearly over the iterations shown.}
	\label{fig:convergencehistories}
\end{figure}

Except for the generation of the finite element simulations, the project was exclusively implemented in \python using \tensorflow~\cite{tensorflow2015-whitepaper} for neural network training.
All computations were carried out on a desktop machine with an Intel Core i7-13700K processor and 128\,GB RAM.
To test our setup, we generated synthetic data resembling lung images.
The images consisted of two ellipses next to each other, with a fixed contrast to the background.
Moderate noise was applied to both semi-axis lengths and the rotation angle of each ellipse.
The ellipses were then blurred by convolution with a Gaussian kernel.
To simulate lung collapse, we completely removed one of the two ellipses with a fixed probability of $0.25$.
Pixel values were bounded by $a=1$ and $b=5$.
Using this we generated data sets with images of size $16 \times 16$, consisting of $9500$ training images, $500$ validation images and $1000$ test images (see \cref{fig:cvaesummary:samples}).
For this simple data set we chose a latent dimension of $\latentdimension = 9$, \ie codes $(z,\lift) \in \Delta_{\latentdimension-1} \times \R$ with $8$ simplex coordinates.
The regularizing term $\mathcal{L}_{\mathrm{KL}}$ was weighted with $\beta_1=0.05$.
The margin for the training penalty $\mathcal{L}_+$ was chosen as $\margin=0.95$ and the weight as $\beta_2=40$.
Networks were trained using the \adam optimizer~\cite{kingmaAdamMethodStochastic2015} with learning rate $2\cdot 10^{-3}$ and batch size $32$. 
Training was terminated after at most $3000$ epochs, or when the reconstruction loss on the validation images did not improve for $100$ epochs in which case the best weights were restored.
Afterwards training was refined for $60$ epochs with learning rate $10^{-4}$ and $\beta_2=800$.
Using this regimen, the concave networks yielded meaningful representations of the data set (cf.~\cref{fig:cvaesummary}) and the necessary conditions (i)--(iv) from \cref{sec:cvae} were met.
In particular $\decoder(\polk{0}) \subset \R^\numpixels_{>0}$.
Next, we generated the elementary stiffness matrices $B_i$, $i = 1,\dots, \numpixels$ and $P$ necessary for the evaluation of the Neumann-to-Dirichlet operator \ntd using \comsol~\mbox{\cite{comsol64}}.
On each of the $4$ sides, $16$ simulated electrodes were attached to the $16$ boundary pixels of this side.
With one electrode grounded, we get $\ntddimension = 4 \cdot 16 - 1 = 63$, so $\ntd: \R^{256}_{>0} \to \symmpd^{63} \subset \R^{63\times 63}$.
We use the same FEM discretization for forward operator and reconstruction, so we commit an inverse crime.
For a true solution $\truesolution$ we simulated measurement noise $\noisemat$ by setting
\begin{equation*}
	\noisemat
	:=
	\delta \frac{Q}{\| Q \|_F},\quad Q \in [-1,1]^{63\times 63}
\end{equation*}
where $Q$ has independent, uniformly distributed entries.
We ensure $\Ydelta \in \symmpd^{63}$ by applying the transformation $A \mapsto \sqrt{A^TA}$ to $\Yhat + \noisemat$.
Noise levels were chosen relative to the data, \ie $\delta := \relnoise \, \| \ntd(\truesolution) \|_F$ with nominal relative noise level $\relnoise \geq 0$.
As a baseline local optimizer, we chose \scipy's Trust Region Reflective (\trr) algorithm~\cite{2020SciPy-NMeth,branchSubspaceInteriorConjugate1999}, a standard least-squares optimizer, applied to the problem
\begin{equation}\label{eq:lsq}
	\| \Ydelta - \ntd(x) \|_F^2 + \alpha \| x \|^2_2 \to \min!, 
	\quad \st \quad x \in [a,b]^\numpixels \tag{LSQ}
\end{equation}
Regularization is necessary, since the problem is poorly conditioned (see left panel in \cref{fig:jacobianspectrum}).
We chose $\alpha=10^{-5}$, as it yielded the visually best reconstructions for a small range of values.
To examine the influence of the dimension reduction, we applied the same method to the problem
\begin{equation}\label{eq:lsqdr}
	\| \Ydelta - \ntd(\decoder(z,a)) \|_F^2 \to \min!,
	\quad \st \quad z = \bigl(\softmax(\xi)_i\bigr)_{i=1}^{\latentdimension-1},\, \xi \in \R^{\latentdimension}. \tag{LSQDR}
\end{equation}
Here, we optimize over the same \softmax parametrization $z$ as in the CVAE but fix the known value of $\lift=a$.
We used no additional regularization term in \cref{eq:lsqdr}, since the dimension reduction has a regularizing effect, as can be seen in \cref{fig:jacobianspectrum} which shows the Jacobian of $\ntd \circ \decoder$ with respect to $p = (z,\lift)$. 
For each test image shown below, we ran \trr from $20$ random starting points for both problems, with at most $100$ iterations per run.
For \cref{eq:lsqdr}, $z$ was drawn uniformly from the simplex $\Delta_{\latentdimension-1}$; for \cref{eq:lsq}, each pixel was drawn uniformly from $[a,b]$.
While \cref{eq:lsq} is poorly conditioned, \trr still reliably reconstructs images to a reasonable accuracy in the noiseless case.
In particular, the image errors vary little between starting points, although all runs stopped at the iteration limit (see \cref{fig:bestworstnoise0}).
We attribute this to the effectiveness of linearization for shape recovery in related settings \cite{harrachExactShapeReconstructionOneStep2010}.
In contrast, the added dimension reduction improves the reconstruction quality in the best case, but makes the reconstruction sensitive to the starting point for some test images (see again \cref{fig:bestworstnoise0}, top row).
Next a noise of magnitude $\relnoise = 0.01$ was added. 
Runs were stopped as soon as the residual satisfied $\| \Ydelta - \ntd(x) \|_F \leq \tau \delta$ with $\tau = 1.1$.
Reconstruction quality of the local method without dimension reduction significantly deteriorates (\cref{fig:bestworst}).
While \trr applied to \cref{eq:lsqdr} is still able to reconstruct the true solution for good initial points, other starts yield poor reconstructions.
OA certifies $\optthreshold$-optimality for \cref{eq:DROAproblem}, without the need for a starting value.
To see how useful this guarantee is in practice, we applied  \cref{algo:OA} to \cref{eq:DROAproblem}.
For the inner point update \cref{eq:innerpointupdate} we used the margin $\eta = 10^{-2}$ and the step weight $\omega = 0.5$; the largest admissible step $h_k$ is found by bisection.
The initial point must therefore satisfy $g(\innerpointk{0}) \leq -10^{-2}$ for the constraint used in each run.
As mentioned, the inner point construction from \cref{eq:analyticalinnerpoint} is very conservative.
Instead we choose the initial inner point as $\innerpointk{0} := (z_0, \lift_0)$ as follows: $z_0 := \frac{1}{\latentdimension}\mathbbm{1} \in \R^{\latentdimension-1}$ is the barycenter of $\Delta_{\latentdimension-1}$ and the lift $\lift_0 := 1.1 \max_{i} \bigl(x_{\max} - \decoder(z_0, 0)\bigr)_i$, where $x_{\max}$ denotes the pixelwise maximum of the training images.
This choice satisfied $g(\innerpointk{0})< -10^{-2}$ for all images, so $\polk{0} = \Delta_{\latentdimension-1} \times [a, \lift_0]$ was used in all runs.
Boundary projections were performed using bisection until \cref{eq:pproj_reltol} holds with $\rho = 10^{-2}$.
Iterations were limited to a maximum of $10^4$ and the number of vertices to $2.5 \cdot 10^7$ ($7.5 \cdot 10^7$ for three runs of the slack experiment below, which exceeded $2.5 \cdot 10^7$ vertices); no run needed more than $2400$ iterations or $4.2 \cdot 10^7$ vertices.
With these choices all runs terminated by the bound gap criterion $\OAubk{k} - \OAlbk{k} \leq \optthreshold$.
We did $20$ test runs with images from the test set and threshold $\optthreshold = 10^{-5}$ first without noise (cf.~\cref{fig:convergencehistories}).
All noiseless runs reached the prescribed gap in fewer than $1000$ iterations with the runtime varying greatly between samples, from $16$\,s to $31$\,min.
The number of vertices grew faster than linearly over the iterations (cf.~\cref{fig:convergencehistories}).
The runs gave reconstructions close to the test images.
\begin{figure}[tbhp]
	\centering
	\begin{subfigure}{\textwidth}
		\centering
		\input{slack_scans.pgf}
		\caption{Final relative image error for OA applied to  \cref{eq:DROAproblemslack} versus $\gamma$.}
		\label{fig:slackscanerrors}
	\end{subfigure}
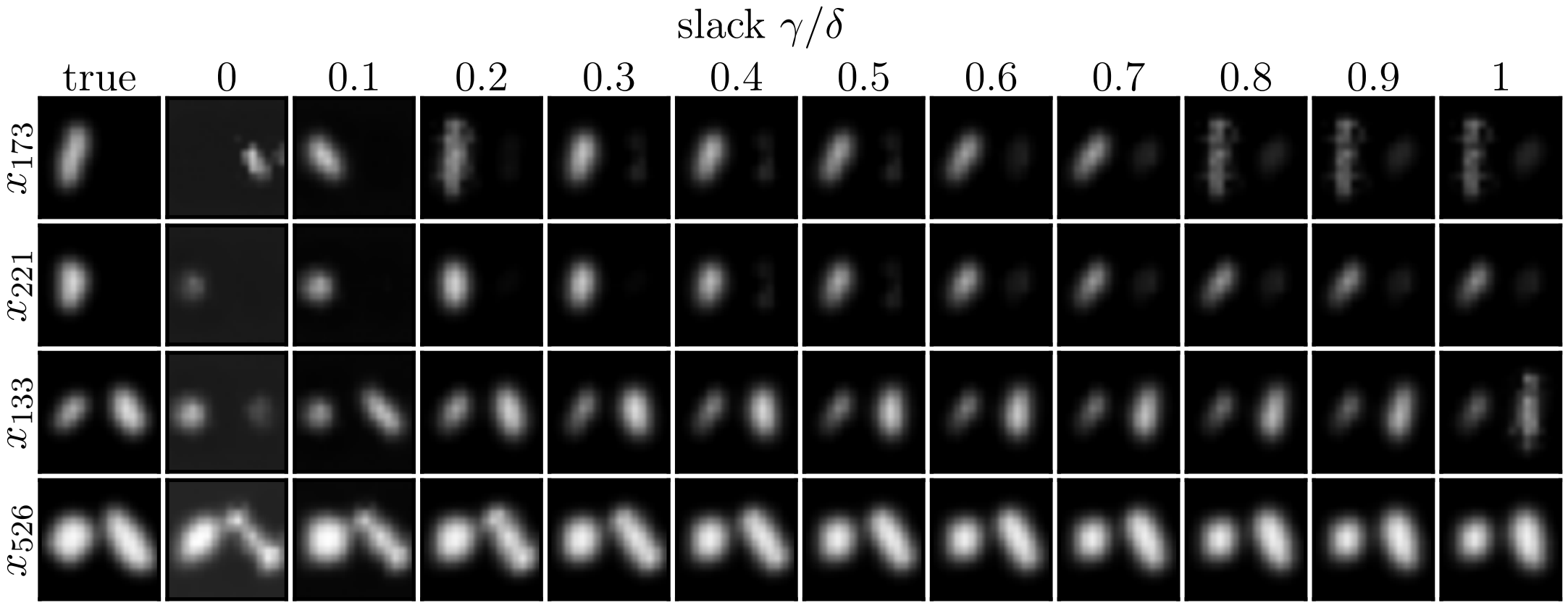
	\begin{subfigure}{\textwidth}
		\centering
				\input{slack_scans_images.pgf}
		\caption{True solution $\truesolution$ (left) and reconstructions $\decoder(\slacklatent)$ for $\gamma/\delta = 0, 0.1, \dots, 1$ from left to right}
		\label{fig:slackscanimages}
	\end{subfigure}
	\caption{Reconstructions $\decoder(\slacklatent)$ for four test images with $\relnoise = 10^{-2}$ and $\gamma/\delta \in \{0, 0.1, \dots, 1\}$: relative image error of $\decoder(\slacklatent)$, obtained by applying OA to \mbox{\cref{eq:DROAproblemslack}}, over $\gamma/\delta$ (top) and the reconstructions themselves (bottom). Black dotted: $\lambda_{\max}(\ntd(\truesolution) - \Ydelta)/\delta$, the threshold for $\gamma/\delta$ at which the true conductivity satisfies the Loewner inequality; red dashed: the estimate $\hat{\gamma}/\delta = \sqrt{2/\ntddimension}$ of \cref{eq:sqrtslack}.}
	\label{fig:slackscans}
\end{figure}
Like for the local methods, we tested OA reconstructions for measurements with simulated noise of $\relnoise=0.01$.
With measurement noise, the true conductivity may violate the Loewner inequality $\ntd(\truesolution) \semdefleq \Ydelta$, so even an exact latent representation $\truesolution = \decoder(\truelatent)$ can be infeasible for \cref{eq:DROAproblem}. 
We therefore also consider the relaxed problem
\begin{equation*}\label{eq:DROAproblemslack}
	\frac{1}{\ntddimension}\trace{\Ydelta -\ntd(\decoder(p))} \rightarrow \min ! \quad  \st \quad p \in \polk{0}, \quad  \ntd(\decoder(p)) \semdefleq \Ydelta + \gamma I \tag{\ensuremath{\gamma P_{DR}}}
\end{equation*} 
with a slack parameter $\gamma \geq 0$.
For given $\gamma \geq 0$, we denote the solution of \cref{eq:DROAproblemslack} computed by OA by $\slacklatent$.
\newpage
We evaluated the reconstruction quality for several $\gamma$-values (\cref{fig:slackscans}).
For these examples, relaxing the Loewner inequality improved the reconstructions over a range of $\gamma$ values.
The choice $\gamma=\delta$ yielded poor reconstructions.
To motivate a choice of $\gamma$, consider the value of the unrelaxed constraint at the true conductivity (using the notation from \cref{eq:GCPfg})
\begin{equation*}
	g(\truesolution) 
	= 
	\lambda_{\max} \Big(\underbrace{\ntd(\truesolution) - \Ydelta}_{:=N}\Big),
\end{equation*}
\ie the largest eigenvalue of the effective noise $N \in \symm^m$.
As a heuristic, we approximate $N \approx -\tfrac{1}{2}(\noisemat + \noisemat^T)$. 
For the normalized noise used here, the expected squared Frobenius norm of this symmetric part is $\tfrac{(\ntddimension+1)\delta^2}{2\ntddimension}$, suggesting $\| N \|_F^2\approx \tfrac{\delta^2}{2}$. 
For this symmetric approximation, the semicircle law suggests a spectral edge near $\tfrac{2\|N\|_F}{\sqrt{\ntddimension}}$ \cite{andersonIntroductionRandomMatrices2010}.
This motivates the estimate
\begin{equation}\label{eq:sqrtslack}
	\lambda_{\max}(N) 
	\approx
	\hat{\gamma}
	:=
	\sqrt{\frac{2}{\ntddimension}}\,\delta, 
\end{equation}
see \mbox{\cref{fig:slackscans}}.
\cref{fig:oaoverviewslack} shows the reconstructions obtained with this choice. \cref{tab:runtimes} reports the timings for OA.

\begin{figure}[tbhp]
	\centering
		\input{oa_overview_rel0.01_slack0.1782.pgf}
	\caption{Reconstruction of \cref{algo:OA} applied to \cref{eq:DROAproblemslack} with $\gamma = \sqrt{2/\ntddimension}\,\delta$ (cf.~\cref{eq:sqrtslack}) for the $20$ test images of \cref{fig:convergencehistories} with $\relnoise = 10^{-2}$.}
	\label{fig:oaoverviewslack}
\end{figure}

\begin{table}[tbhp]
	\centering
	\caption{Runtimes and iterations of the OA runs for the $20$ test images of \cref{fig:convergencehistories,fig:oaoverviewslack}, one run at a time with the objective evaluated on $24$ processes, and the share of the total runtime of all $20$ runs spent on the evaluations of $f$.}
	\label{tab:runtimes}
	{\footnotesize
\begin{tabular}{@{}c l l r r@{}}
\toprule
$\relnoise$ & Method & Runtime, median (min--max) & $f$ evaluations & Iterations, median (max) \\
\midrule
$0$ & OA & 4\,min (16\,s--31\,min) & 84\,\% & 174 (461) \\
$10^{-2}$ & OA, \cref{eq:DROAproblem} & 26\,s (4.2\,s--7\,min) & 50\,\% & 62 (387) \\
$10^{-2}$ & OA, \cref{eq:DROAproblemslack}, $\gamma$ from \cref{eq:sqrtslack} & 31\,min (39\,s--10.0\,h) & 93\,\% & 683 (2397) \\
\bottomrule
\end{tabular}
}

\end{table}

\section{Discussion}\label{sec:discussion}

Local least-squares reconstructions were generally accurate for the noiseless test problem, but their image errors depended on the starting point and the noise level.
In contrast, OA applied to the CVAE-reduced problem found global $\optthreshold$-optimal solutions of \mbox{\cref{eq:DROAproblem}} for the $20$ noiseless test images, as shown by the final gaps in \cref{fig:convergencehistories} (cf.~\cref{thm:oaconvergence}).
With noisy data, relaxing the Loewner constraint improved the reconstructions in our tests (cf.~\cref{eq:sqrtslack}).
The relaxation parameter was calibrated to the simulated noise model.
With $\gamma$ from \cref{eq:sqrtslack}, run-times ranged from $39$\,s to $10.0$\,h per image (median $31$\,min) for $\relnoise = 10^{-2}$.
The majority of this runtime ($93\,\%$, \cref{tab:runtimes}) is spent with function evaluations on the set of polytope vertices.
Algorithms that avoid full vertex enumeration exist (Section 7.2.2 of \cite{tuyConvexAnalysisGlobal2016}), but the more fundamental limitation lies in the formulation itself: an optimum is attained at an extreme point of the feasible set, whose boundary depends on the measurements.
Measurement noise can make the true conductivity violate the Loewner inequality, and decoder approximation error can prevent exact data fitting even without noise.
A guarantee on the objective gap alone therefore gives no bound on image error in the presence of these effects.
Combining an outer global optimization with an inner local solver seems a promising way to approach the shortcomings of both methods.
For exact data, a residual criterion guarantees an eventual switch to local iterations for a related discretized coefficient problem \cite{harrachFullyGlobalizedSolver2026}. 
A transition criterion with a reconstruction guarantee for noisy data and an inexact decoder remains open.

\section*{Acknowledgments}
During the preparation of this work, the authors used Claude (Anthropic), accessed via Claude Code, for writing assistance, including language editing, drafting and revising text passages and proofs, and for programming assistance, including implementing, debugging, and documenting the code for the numerical experiments and figures.
The authors also used OpenAI Codex to assist with mathematical and editorial revisions and literature review. The authors assume responsibility for all content.

\section*{CRediT authorship contribution statement} \textbf{Andrej Brojatsch:} Resources.
\textbf{Bastian Harrach:} Conceptualization, Methodology, Supervision.
\textbf{Johannes Wagner:} Methodology, Software, Formal analysis, Investigation, Validation, Visualization, Writing -- original draft.
\newpage
\bibliographystyle{siamplain}
\bibliography{references}
\end{document}